\documentclass[11pt]{amsart}

\usepackage{amssymb}
\usepackage{mathrsfs}
\usepackage{amscd}
\usepackage{amsmath, amssymb}
\usepackage{amsfonts}
\usepackage[colorlinks,linkcolor=blue,citecolor=blue, pdfstartview=FitH]{hyperref}
\usepackage[all]{xy}

\numberwithin{equation}{section}

\theoremstyle{plain}
\newtheorem{thm}{Theorem}[section]
\newtheorem{theorem}[thm]{Theorem}

\newtheorem{proposition}[thm]{Proposition}

\theoremstyle{definition}

\newtheorem{remark}[thm]{Remark}

\newtheorem{example}[thm]{Example}

\newtheorem{defn-thm}[thm]{Definition-Theorem}

\newcommand{\C}{{ \mathbb{C} }}
\newcommand{\Z}{{ \mathbb{Z} }}

\begin{document}

\title{A simply connected non-Stein open surface with pinched negative holomorphic bisectional curvature}
\author{Wei Xia}
\address{Wei Xia, Mathematical Science Research Center, Chongqing University of
Technology, Chongqing, P.R.China, 400054.} \email{xiawei@cqut.edu.cn,
xiaweiwei3@126.com}

\thanks{This work was partially supported by the Special Project of Chongqing Municipal Science and Technology Bureau [Grant Number 2025CCZ015].}
\date{\today}

\begin{abstract}
We construct a complete, noncompact, simply connected K\"ahler surface
with pinched negative holomorphic bisectional curvature. It contains a
compact complex curve and is therefore not Stein. This gives a negative
answer to the noncompact surface case of
Problem~35 in Yau's 1982 problem list.
Every bounded holomorphic function on this surface is constant.
We also construct a simply connected non-Stein quasi-projective surface
with a complete K\"ahler metric of strictly negative holomorphic
bisectional curvature. The two surfaces are not biholomorphic.
\end{abstract}

\maketitle
\raggedbottom

\section{Introduction}\label{sec:intro}

Two consecutive questions in Yau's 1982 problem list
\cite[Problems~34 and~35]{Yau82Problems} ask how the sign of holomorphic
bisectional curvature determines the complex structure of a complete
K\"ahler manifold. We write $\operatorname{HBC}$ for this curvature and
$K$ for Riemannian sectional curvature. All manifolds are assumed connected.

\smallskip
\noindent\textbf{Positive curvature.}
Yau's uniformization conjecture \cite[\S\,9(b), p.~45]{Yau82Survey}
asserts that a complete noncompact K\"ahler manifold of complex dimension
$n$ with $\operatorname{HBC}>0$ is biholomorphic to $\C^n$. Simple
connectivity is not assumed. In the compact case,
the Frankel conjecture, proved by Mori \cite{Mori79} and Siu--Yau
\cite{SY80}, identifies the manifold with $\mathbb P^n$.

\smallskip
\noindent\textbf{Negative curvature and Steinness.}
Yau's Problem~35 asks if a complete simply connected K\"ahler manifold
with $\operatorname{HBC}<0$ must be Stein. Recall that a complex
manifold $X$ is \emph{Stein} if it is holomorphically separable and
holomorphically convex \cite[Chapter~2]{Forstneric17Stein}. The first
condition means that for any distinct $x,y\in X$ there is a function
$f\in\mathcal O(X)$ with $f(x)\ne f(y)$. The second means that for
every nonempty compact set $A\subset X$, its holomorphic hull
\[
\widehat A_X=\{x\in X: |f(x)|\le\max_A|f|\ \text{for all }f\in\mathcal O(X)\}
\]
is compact in $X$.

Wu proved that a complete simply connected K\"ahler manifold is Stein
if $K\le0$ \cite{Wu67K,GreeneWu71}. Griffiths and Shiffman
\cite{Griffiths71,Shiffman71} give a different criterion. A complete
K\"ahler manifold of complex dimension $n$ with nonpositive holomorphic
sectional curvature is Stein if it admits a locally biholomorphic map
to $\C^n$. Siu recorded this
criterion and a related conjecture for simply connected manifolds
\cite[Theorem~8.2 and Conjecture~8.3]{Siu78Levi}.

Yau's Problem~35 also covers compact manifolds. Any compact simply
connected K\"ahler manifold of positive dimension with
$\operatorname{HBC}<0$ would therefore be a counterexample. Its metric
is complete by compactness, and the maximum principle makes every
holomorphic function constant, precluding holomorphic separability.

A recent preliminary research edition of Yau's 1982 problem list,
\emph{Commentary on Problem Section} \cite{Commentary26}, reviews
progress on the original 120 problems and discusses several related
questions. Its discussion of Problem~35 \cite[p.~209]{Commentary26}
recalls a reduction to surfaces that Wu and Zheng
\cite[p.~264]{WuZheng02} attribute to Bun Wong. Wong constructed
simply connected projective surfaces with ample cotangent bundle
\cite{Wong84}. More generally, Debarre \cite[Proposition~28]{Debarre05}
proved that the fundamental group of any smooth projective variety can
be realized by a smooth projective surface with ample cotangent bundle.
Taking the variety to be an elliptic curve gives the group $\Z^2$,
which also occurs in our construction in Section~\ref{sec:proof}.

A K\"ahler metric $g$ on a complex manifold $X$ has
negative holomorphic bisectional curvature if and only if the Hermitian
metric induced by $g$ on the holomorphic tangent bundle $T^{1,0}X$ is
Griffiths negative. For compact $X$, Kobayashi's theorem
\cite[Theorem~5.1]{Kobayashi75} implies that if the cotangent bundle
$\Omega_X^1$ is ample, then $T^{1,0}X$ admits a convex complex Finsler
structure of negative curvature. The theorem does not assert that this
structure is induced by a K\"ahler metric and thus does not by itself
establish the existence of a K\"ahler metric with negative holomorphic
bisectional curvature.

In a paper first circulated in 2018 and published in 2022, Mohsen
\cite{Mohsen22} constructed compact examples with the required curvature.
For every $d\ge 2$, his construction gives a smooth complete intersection of dimension
$d$ in $\mathbb P^{4d-1}$ with strictly negative bisectional curvature
for the induced Fubini--Study metric. Lefschetz gives simple connectivity.
These compact manifolds give a negative answer to Problem~35.

\subsection{From compact examples to open manifolds.}
Removing a point from one of Mohsen's manifolds leaves a noncompact
manifold with an incomplete metric. Hanyu Wu
and Bo Yang \cite{WuYang26} give a different construction.
Let $(Z,\omega_Z)$ be a positive-dimensional compact K\"ahler manifold with
$\operatorname{HBC}<0$, and let $L_Z$ be a Hermitian holomorphic line
bundle with curvature $-\lambda\omega_Z$ for some $\lambda>0$.
For every $r\ge 1$, the total space of $L_Z^{\oplus r}$ admits a complete
K\"ahler metric with $\operatorname{HBC}<0$. Fiberwise
contraction gives a deformation retraction onto the zero section,
so the total space has fundamental group $\pi_1(Z)$. The zero section
is a positive-dimensional compact complex submanifold, which rules
out Steinness.

Wu and Yang apply their construction to a complete intersection of
dimension $d\ge 3$ obtained by Mohsen. The commentary
\cite[pp.~210--212, Proposition~35.5 and Corollary~35.6]{Commentary26}
explains why $d=2$ also works. On such a complete intersection $Z$ the
restricted tautological bundle $L_Z=\mathcal O(-1)|_Z$ already has curvature
$-\omega_Z$ for the induced Fubini--Study form. No computation of
$H^2(Z,\Z)$ is needed. In fact, writing $\rho:L_Z\to Z$ and $t$ for the
squared fiber norm, the commentary gives the explicit metric
\[
\widetilde\omega=\rho^*\omega_Z+i\partial\bar\partial(t+t^2).
\]
In its normalization the vertical holomorphic sectional curvature is
$-4/(1+4t)^3$, which tends to zero along each fiber. This yields
noncompact counterexamples in every complex dimension $d+1\ge 3$.

No K\"ahler metric on this total space can have holomorphic
bisectional curvature bounded above by a negative constant. Indeed, write $V$ for the total
space of $L_Z^{\oplus r}$, where $r\ge 1$. Fix $z\in Z$ and a nonzero
vector $v$ in the fiber $V_z$. The map
\[
\iota_v:\C\longrightarrow V,\qquad \zeta\longmapsto \zeta v,
\]
is a holomorphic embedding with image in $V_z$. Equip $\C$ with
its Euclidean metric $g_0$, which is complete and has zero Ricci curvature.
If a K\"ahler metric $g$ on $V$ satisfied $\operatorname{HBC}_g\le -a$
for some constant $a>0$, Yau's Schwarz lemma
\cite[Theorem~2, (24)]{Yau78a} would give
\[
\iota_v^*g\le \frac{0}{-a}\,g_0=0.
\]
This contradicts the positivity of $\iota_v^*g$, since $\iota_v$ is
an immersion. Only the source metric $g_0$ needs to be complete, so the
obstruction applies even to incomplete K\"ahler metrics on $V$.

\subsubsection{The noncompact surface question.}
To obtain a surface this way one would need a compact negatively curved
base curve. Such a curve has genus at least two, so the total space cannot
be simply connected. At the other extreme, every open Riemann surface is
Stein. This leaves the following question raised in the commentary
on Problem~35 \cite[p.~215, item~1]{Commentary26}.
\emph{Must every complete noncompact simply connected K\"ahler surface
with strictly negative holomorphic bisectional curvature be Stein?}

\begin{theorem}\label{thm:main}
There exists a complete noncompact simply connected K\"ahler surface
$(M,g_M)$ containing a compact complex curve and satisfying
\[
-b\le\operatorname{Bisec}_{g_M}(U,V)\le -a<0
\]
for some $0<a\le b$ and all unit $(1,0)$-vectors $U,V$ at the same point.
In particular, $M$ is not Stein. Every bounded holomorphic function on
$M$ is constant.
\end{theorem}

We reverse the roles of base and fiber. On a compact surface $S$
we arrange that a map $f:S\to E$ to an elliptic curve induces an
isomorphism on fundamental groups. Base change by $\C\to E$ then
gives the universal cover of $S$ and preserves the curvature bounds
by local isometry. For every regular value $p\in E$, each lift of $p$ to $\C$
determines a compact curve in the universal cover mapped biholomorphically
onto $f^{-1}(p)$.

Section~\ref{sec:criterion} explains why such curves obstruct Steinness.
Section~\ref{sec:proof} gives the proof of Theorem~\ref{thm:main}.
In Section~\ref{sec:open} we construct a second surface by removing
one fiber of a map to $\mathbb P^1$. We show that any biholomorphism
between the two surfaces would identify the critical values of their
projections to $\C$, yet only the first projection has infinitely many.

\subsection{Related work}
Mok \cite{Mok26ICM} surveys uniformization in higher-dimensional complex
geometry. Chen--Zhu \cite{CZ21Survey} and Liu \cite{Liu23ICM} review
progress on Yau's uniformization conjecture for complete noncompact
K\"ahler manifolds with positive bisectional curvature. For the links
between negative curvature, Kobayashi hyperbolicity, and positivity of
the canonical bundle, see Diverio \cite{Diverio21Survey}. In the
following selective overview, we begin with the compact case and then
turn to the questions of uniformization, Steinness, and bounded
holomorphic functions on noncompact manifolds (see \cite{Commentary26} for more information).

\smallskip
\noindent\textbf{Curvature on compact manifolds.}
On a compact K\"ahler manifold, negative holomorphic bisectional
curvature implies that the canonical bundle is ample, as one sees by
taking the Ricci trace. Under the weaker assumption of negative
holomorphic sectional curvature, Wu--Yau \cite{WuYau16} proved
ampleness in the projective case and Tosatti--Yang \cite{TosattiYang17}
proved it in the compact K\"ahler case. Wu--Yau
\cite[Corollary~6]{WuYau16Remark} and Diverio--Trapani
\cite{DiverioTrapani19} proved that the canonical bundle is ample
even when the holomorphic sectional curvature is \emph{quasi-negative}.
As Mohsen's examples illustrate, ampleness of the canonical bundle
does not preclude simple connectivity.

For a compact relative K\"ahler
fibration $p:X\to B$, Wan \cite{Wan26} constructs K\"ahler metrics
with $\operatorname{HBC}<0$ on $X$ under two assumptions. The base
$B$ carries a K\"ahler metric with $\operatorname{HBC}<0$, and the
relative K\"ahler form induces a Griffiths negative Hermitian metric
on the relative tangent bundle $T_{X/B}=\ker dp$.
The base of $f:S\to E$ is elliptic and hence admits no metric of
strictly negative curvature by Gauss--Bonnet. We obtain the metric
on $S$ by restricting the ambient product metric.

\smallskip
\noindent\textbf{Related uniformization results.}
Mok \cite{Mok84} embedded complete K\"ahler manifolds of positive
bisectional curvature as affine algebraic varieties under maximal
volume growth and quadratic scalar curvature decay.
Chen--Tang--Zhu \cite{CTZ04} proved a uniformization theorem for
surfaces under additional geometric assumptions. Chen--Zhu \cite{CZ05}
studied volume growth and curvature decay, and Ni \cite{Ni05} developed
estimates using ancient solutions of the K\"ahler--Ricci flow.
Under maximal volume growth, Chau--Tam \cite{CT06} proved uniformization
for bounded nonnegative bisectional curvature, and Liu \cite{Liu19}
removed the curvature bound. An OpenAI preprint of September 23, 2026
\cite{OAI:Uniformization-of-complete-Kahler-manifolds-with-positive-bisectional-curvature-September-23-2026} claims a proof for strictly positive bisectional
curvature in every dimension without additional curvature bounds,
volume growth assumptions, or curvature decay hypotheses.

\smallskip
\noindent\textbf{Bounded holomorphic functions and coordinates.}
By Wu's theorem \cite{Wu67K}, a complete simply connected K\"ahler manifold with
$K\le 0$ is Stein. Yau's Problem~38 \cite{Yau82Problems} asks, in
particular, whether $K\le-1$ guarantees a nonconstant bounded holomorphic
function. With two-sided pinching $-b^2\le K\le-a^2<0$, Wu and Yau
\cite[Conjecture~4.3]{WuYauSurvey} ask for a biholomorphism onto a
bounded pseudoconvex domain in $\C^n$. Two OpenAI preprints dated September~25,
2026 report counterexamples to these respective assertions
\cite{OAI:One-sided-negative-sectional-curvature-and-the-holomorphic-Liouville-property-September-25-2026,OAI:A-negatively-pinched-Kahler-threefold-without-bounded-holomorphic-coordinates-September-25-2026}. We compare them with our
surfaces in Section~\ref{sec:bounded}.

\begin{table}[htbp]
\caption{Uniformization questions for complete K\"ahler manifolds}
\label{tab:uniformization}
\centering
\small
\renewcommand{\arraystretch}{1.2}
\begin{tabular*}{\linewidth}{@{\extracolsep{\fill}}llll@{}}
\hline
\textbf{Curvature} & \textbf{Hypothesis} & \textbf{Target} & \textbf{Status}\\
\hline
$\operatorname{HBC}>0$ & Compact & $\mathbb P^n$ & Proved \cite{Mori79,SY80}\\
$\operatorname{HBC}>0$ & Noncompact & $\C^n$ & Proof claimed \cite{OAI:Uniformization-of-complete-Kahler-manifolds-with-positive-bisectional-curvature-September-23-2026}\\
$\operatorname{HBC}<0$ & Simply connected & Stein & False \cite{Mohsen22}\\
$K\le-1$ & Simply connected & $H^\infty\ne\C$ & Reported false \cite{OAI:One-sided-negative-sectional-curvature-and-the-holomorphic-Liouville-property-September-25-2026}\\
$-b^2\le K\le-a^2$ & Simply connected & Bounded domain & Reported false \cite{OAI:A-negatively-pinched-Kahler-threefold-without-bounded-holomorphic-coordinates-September-25-2026}\\
\hline
\end{tabular*}
\end{table}

Table~\ref{tab:uniformization} summarizes the five questions, with
$0<a\le b$ in the last row. Our proofs are independent of these preprints.
In the complete noncompact setting, Problem~34 predicts that positive
bisectional curvature determines the biholomorphism type. By
Theorem~\ref{thm:main}, even pinched negative bisectional curvature
and simple connectivity together do not ensure holomorphic separability.
Section~\ref{sec:wu} explains why this is consistent with Wu's theorem.
\section{Construction of the non-Stein surface}\label{sec:construction}

\subsection{Steinness and compact fibers}\label{sec:criterion}
A complex manifold $X$ is Stein if and only if it admits a smooth
strictly plurisubharmonic exhaustion. An equivalent condition is the existence of a proper
holomorphic embedding of $X$ into some $\C^m$ \cite[Chapter~2]{Forstneric17Stein}.

For the surfaces considered here, the following criterion is more direct.
A holomorphically convex manifold is Stein if and only if it contains
no compact analytic subset of positive dimension. Indeed, every
holomorphic function is constant on each compact irreducible analytic
subset by the maximum principle. Conversely, the Remmert reduction of
a holomorphically convex manifold is a proper holomorphic map onto a
Stein space with connected fibers \cite{Catanese15Stein}. In the absence
of positive-dimensional compact analytic subsets, each fiber is a single
point. Holomorphic functions on the Stein space then pull back to
functions separating points of $X$.

In both constructions we have a proper holomorphic map $u:X\to\C$.
For any nonempty compact set $A\subset X$,
\[
\widehat A_X\subset u^{-1}\bigl(\{z\in\C:|z|\le\max_A|u|\}\bigr).
\]
The hull is closed and the set on the right is compact, so $X$ is
holomorphically convex. A single smooth compact connected curve $C$
in a fiber suffices to rule out Steinness. For distinct $p,q\in C$,
the maximum principle gives $F(p)=F(q)$ for every $F\in\mathcal O(X)$.
Alternatively, a strictly plurisubharmonic exhaustion would restrict to
a strictly subharmonic function on $C$, contradicting the maximum
principle at a point of maximum. This obstruction requires no convexity
assumption.

\subsection{Proof of Theorem~\ref{thm:main}}\label{sec:proof}
The key is to choose a compact surface fibering over an elliptic curve
so that passage to the universal cover preserves the compact fibers.

\smallskip
\noindent\textbf{Step 1. The compact surface and its fundamental group.}
We use the following case of Mohsen's theorem \cite{Mohsen22}. On a
smooth complex projective $n$-fold with a Hermitian metric and an ample line bundle
$L$, if $n\ge 4d-1$, then for every sufficiently large $k$ there is a smooth
transverse complete intersection of $n-d$ sections of $L^{\otimes k}$, of complex
dimension $d$, whose induced metric has strictly negative holomorphic bisectional
curvature.

For $d=2$ the theorem applies in ambient dimension seven. For a surface
in $\mathbb P^n$ with the induced Fubini--Study metric, negative
bisectional curvature requires $n\ge5$
\cite[Proposition~35.7]{Commentary26}. Indeed, at a fixed point the
Gauss equation gives $\mathrm{II}(u,v)\ne0$ for all nonzero
$(1,0)$-vectors $u,v$, since the ambient bisectional curvature is
positive. The $n-2$ normal components of $\mathrm{II}$ therefore give
sections of $\mathcal O(1,1)$ on $\mathbb P^1\times\mathbb P^1$
without a common zero. Two such sections must have a common zero
because the self-intersection number of $\mathcal O(1,1)$ is $2$.
Thus $n-2\ge3$.

Take a smooth plane cubic $E$ with a chosen origin, and put
\[
X=E\times\mathbb{P}^6,\qquad
L=\operatorname{pr}_1^*\mathcal{O}_E(1)\otimes\operatorname{pr}_2^*\mathcal{O}_{\mathbb{P}^6}(1).
\]
Here $E$ is an elliptic curve and $L$ is very ample by the Segre embedding. Equip
$X$ with a product K\"ahler metric, for instance the product of the induced
Fubini--Study metric on $E$ and the Fubini--Study metric on $\mathbb{P}^6$. Since
$n=7=4\cdot 2-1$, Mohsen's theorem gives a compact smooth surface
\[
S=\{s_1=\cdots=s_5=0\}\subset X,\qquad
s_i\in H^0(X,L^{\otimes k}),
\]
with strictly negative holomorphic bisectional curvature for its induced K\"ahler
metric $g$. Write $f=\operatorname{pr}_1|_S$.

We recall why the Lefschetz hyperplane theorem applies here. In a smooth connected
complex projective variety of complex dimension $r$, a smooth hyperplane section is
connected for $r\ge 2$ and induces an isomorphism of fundamental groups for
$r\ge 3$. A smooth divisor cut by a section of a very ample bundle is such a
hyperplane section. For the complete intersection above, we can arrange that every
partial intersection is smooth without changing $S$. Indeed, choose successive
independent general linear combinations of the five sections. Outside $S$ their
linear system has no base points, so Bertini's smoothness theorem applies also on
the smooth partial intersections already chosen. Along $S$ the five differentials in
a local trivialization are independent by transversality, so the chosen successive
equations have independent differentials there as well. The line bundle restricts to
a very ample one at every stage. All sections of the flag have dimension at least
two, so the theorem gives connectedness and isomorphisms on $\pi_1$ through the last
step. Thus
\[
\pi_1(S)\xrightarrow{\sim}\pi_1(X)
\xrightarrow[(\operatorname{pr}_1)_*]{\sim}\pi_1(E)\simeq\Z^2.
\]
The second isomorphism follows from simple connectedness of $\mathbb{P}^6$. In
particular $f_*$ is an isomorphism. Hence $f$ is nonconstant and surjective, since
its image is open by holomorphicity and closed by compactness.

The critical values of $f$ form a finite set $D\subset E$. Indeed the critical locus
is algebraic, its image is closed algebraic by projectivity, and Sard's theorem
makes this image a proper subset of the curve. For each $p\in E\setminus D$ the
fiber is a smooth compact complex curve, and it is connected. To verify this last
assertion, restrict the five sections to $\{p\}\times\mathbb{P}^6$. Their
differentials there have common kernel of dimension one at every common zero, since
it is exactly $\ker df$ on $TS$. Thus they cut out a transverse complete
intersection of five degree-$k$ hypersurfaces of $\mathbb{P}^6$. The same flag
argument and the connectedness part of Lefschetz apply down to dimension one.

\smallskip
\noindent\textbf{Step 2. Passing to the universal cover.}

Let $q:\C\to E$ be the universal covering by the complex plane. Form the complex
surface
\[
M=S\times_E\C=\{(x,w)\in S\times\C:f(x)=q(w)\}.
\]
Write $\pi:M\to S$ and $h:M\to\C$ for the two projections. For each evenly covered open set $U\subset E$,
$\pi^{-1}(f^{-1}(U))$ is a disjoint union of copies of $f^{-1}(U)$,
one for each sheet of $q$ over $U$. Thus $\pi$ is a holomorphic covering. Fix $x_0\in S$ and $w_0\in q^{-1}(f(x_0))$.
Identify the fiber of $\pi$ over $x_0$ with the period lattice
$\Lambda$ via $(x_0,w)\mapsto w-w_0$. A loop $\gamma$ based at $x_0$
acts by translation by $f_*[\gamma]\in\pi_1(E)\simeq\Lambda$.
Surjectivity of $f_*$ makes this action transitive, so $M$ is connected.
Since $\pi$ is a covering, $\pi_*$ is injective and its image is the
stabilizer of a sheet, namely $\ker f_*$. This kernel is trivial.
Thus $\pi$ is the universal covering of $S$.

The pullback metric $g_M=\pi^*g$ is K\"ahler and complete. Indeed the projected
geodesics extend for all time on the compact surface $S$, and their extensions lift
under the covering by local isometries. The bisectional curvature on pairs of unit
complex tangent vectors on $S$ is continuous and strictly negative on a compact
bundle. Thus there are constants $0<a\le b$ such that
\[
-b\le\operatorname{Bisec}_{\pi^*g}(U,V)\le -a<0
\]
for every pair of unit vectors of type $(1,0)$ on $M$, by local isometry. Since $f$ is surjective, so is $h$, and hence $M$ is noncompact.
The map $h$ is proper because for every compact $K\subset\C$,
$h^{-1}(K)$ is closed in the compact product
$S\times K$.

\smallskip
\noindent\textbf{Step 3. Compact fibers and holomorphic functions.}
Since $q$ is locally biholomorphic and $q\circ h=f\circ\pi$,
the critical values of $h$ form the closed discrete set $q^{-1}(D)$.
For $w\notin q^{-1}(D)$, projection to $S$ identifies $h^{-1}(w)$
biholomorphically with the smooth compact connected curve $f^{-1}(q(w))$.
By Section~\ref{sec:criterion}, $M$ is holomorphically convex but is
not Stein.

More precisely, every $H\in\mathcal O(M)$ has the form $H_0\circ h$
for a unique entire function $H_0$. By the maximum principle $H$ is
constant on each regular fiber. These constants define $H_0$ away from
$q^{-1}(D)$, where it is holomorphic by the existence of local
holomorphic sections of $h$. For a small closed disk about an excluded
point, $H$ is bounded on its compact inverse image. Thus $H_0$ is
bounded on the punctured disk and extends across its center.
The identity $H=H_0\circ h$ holds everywhere by the identity theorem.
Surjectivity of $h$ gives uniqueness and implies that $H_0$ is bounded
whenever $H$ is bounded. In that case Liouville's theorem gives the assertion.\qed

\section{A quasi-projective example}\label{sec:open}

\begin{example}\label{ex:open}
There exists a simply connected non-Stein quasi-projective surface $N$ admitting a
complete K\"ahler metric of strictly negative holomorphic bisectional curvature.
\end{example}

\begin{proof}
Equip $X'=\mathbb P^1\times\mathbb P^6$ with the product Fubini--Study metric.
Applying Mohsen's theorem with $L'=\mathcal O_{X'}(1,1)$ and $(n,d)=(7,2)$, we
obtain a smooth transverse complete intersection
\[
Y=Z(s_1,\ldots,s_5)\subset X',\qquad
s_i\in H^0(X',\mathcal O_{X'}(k,k))
\]
whose induced metric $g_Y$ has strictly negative holomorphic bisectional curvature.

Fix $\infty\in\mathbb P^1$ and set $B=\{\infty\}\times\mathbb P^6$. Transversality
and strict negativity persist under sufficiently small perturbations of the five
sections, by compactness and smooth dependence of the induced metrics. In the
embedding defined by $(L')^{\otimes k}$, choose the five hyperplanes successively
in a product of neighborhoods small enough to preserve both properties.
More precisely, put $Y_0=X'$ and let $Y_j$ be the intersection of $Y_{j-1}$
with the $j$-th hyperplane. At each step Bertini's theorem allows us to
require smooth hyperplane sections of both $Y_{j-1}$ and $Y_{j-1}\cap B$.
We also require the hyperplane to lie in the dense open set given by
Hamm--L\^e \cite[Theorem~1.1.3(ii)]{HammLe85} for $Y_{j-1}\setminus B$.
These finitely many open dense conditions can be met arbitrarily close
to the original hyperplane. Relabel the perturbed surface $Y_5$ as $Y$
and its induced metric as $g_Y$. Transversality to $B$ implies that
$\infty$ is a regular value of the projection to $\mathbb P^1$.

Write $p=\operatorname{pr}_1|_Y$ and put
\[
N=Y\setminus p^{-1}(\infty),\qquad r=p|_N:N\longrightarrow\C.
\]
For $1\le j\le5$, Hamm--L\^e gives $Y_{j-1}\setminus B$ up to homotopy
by attaching cells to $Y_j\setminus B$ of real dimension at least
$\dim_{\C}Y_{j-1}=8-j$. This lower bound is at least three, so the
inclusion preserves connected components and induces an isomorphism
on fundamental groups. Starting from $X'\setminus B=\C\times\mathbb P^6$,
we conclude that $N$ is connected and simply connected.

On each fiber $\{p_0\}\times\mathbb P^6$ the five equations restrict
to homogeneous forms of positive degree $k$. Their common zero locus
is nonempty by the projective dimension theorem. Thus $p$ is surjective.
Since $p$ is proper and $N=p^{-1}(\C)$, its restriction $r$ is a proper
surjection onto $\C$. In particular, $N$ is noncompact.
The argument in Step~1 of Section~\ref{sec:proof}
shows that $r$ has finitely many critical values and that its regular
fibers are connected compact curves. Thus $N$ is holomorphically convex
and fails to be Stein by Section~\ref{sec:criterion}. As in Step~3 of
Section~\ref{sec:proof}, every holomorphic function on $N$ factors through $r$, so every bounded one is constant.

Let $g_0=|dz|^2$ on $\C$. The graph of $r$ is the closed submanifold
$\{(y,z)\in Y\times\C:p(y)=z\}$ of the complete product. Thus $g_N=g_Y|_N+r^*g_0$ is
a complete K\"ahler metric. For nonzero $u,v\in T^{1,0}_xN$ the Gauss equation for
the graph gives
\[
R^{g_N}(u,\bar u,v,\bar v)
=R^{g_Y}(u,\bar u,v,\bar v)-\|\mathrm{II}(u,v)\|^2<0,
\]
where $\mathrm{II}$ is the second fundamental form of the graph.
\end{proof}

\begin{remark}\label{rem:pinching}
The metric $g_N$ has holomorphic sectional curvatures approaching zero near the
deleted fiber. Indeed, since $\infty$ is a regular value, we can take local
coordinates $(t,w)$ on $Y$ with $t=1/z$ pulled back from the base. On the transverse disk $w=w_0$ with
$t=0$ removed, we have
\[
g_N|_{w=w_0}
=\bigl(1+|z|^{-4}A(1/z)\bigr)|dz|^2,
\]
where $A(t)|dt|^2$ is the restriction of $g_Y$ and $A$ is smooth at $0$. The mixed
derivative $\partial_z\partial_{\bar z}$ of the logarithm of this coefficient is
$O(|z|^{-6})$. Thus the Gaussian curvature $K_{\rm disk}$ tends to zero as $|z|\to\infty$.
For a $g_N$-unit vector $U$ tangent to the disk, the Gauss equation gives
\[
 K_{\rm disk}\le \operatorname{HSC}_{g_N}(U)<0.
\]
Hence $\operatorname{HSC}_{g_N}(U)$ tends to zero as well.
Consequently $g_N$ admits no uniform negative upper bound on its holomorphic
bisectional curvature.
\end{remark}

\begin{proposition}
The surfaces $M$ and $N$ are not biholomorphic.
\end{proposition}

\begin{proof}
The proper surjection $h:M\to\C$ must have a critical point. Otherwise
Ehresmann's theorem would make it a smooth fiber bundle over the
contractible base $\C$. The inclusion of a fiber would then be a
homotopy equivalence, so the fiber would be simply connected.
But a regular fiber is a compact curve of negative Gaussian curvature
by the Gauss equation, hence has genus at least two by Gauss--Bonnet.
Translations by the period lattice of $E$ act on $M$ by
$(x,w)\mapsto(x,w+\lambda)$. Hence each critical value of $h$ gives infinitely many,
whereas $r$ has only finitely many.

If $\Phi:M\to N$ were biholomorphic, the factorization of holomorphic functions
proved above would give entire maps $\alpha,\beta:\C\to\C$ with
\[
r\circ\Phi=\alpha\circ h,\qquad
h\circ\Phi^{-1}=\beta\circ r.
\]
Surjectivity of $h$ and $r$ gives $\beta\circ\alpha=\alpha\circ\beta
=\mathrm{id}_{\C}$. Thus $\alpha'$ never vanishes. Differentiating
the first identity gives
\[
dr_{\Phi(x)}\circ d\Phi_x=\alpha'(h(x))\,dh_x .
\]
Since $d\Phi_x$ is invertible, $x$ is critical for $h$ precisely when
$\Phi(x)$ is critical for $r$. Hence $\alpha$ maps the infinite set of
critical values of $h$ bijectively onto the finite set of critical
values of $r$, a contradiction.
\end{proof}

Table~\ref{tab:surfaces} compares the two constructions. In both cases
the projective Lefschetz theorem identifies the fundamental group of the
compact surface with that of its ambient variety. For $S$, the resulting
isomorphism $\pi_1(S)\simeq\pi_1(E)$ allows us to pass to the universal
cover by a base change. For $Y$, we have $\pi_1(Y)=0$, but removing a
divisor can change the fundamental group. This is why we applied the
Hamm--L\^e theorem directly to the complement in Example~\ref{ex:open}.

The covering $\pi$ preserves lengths locally. In the
coordinates of Remark~\ref{rem:pinching}, a radial segment transverse to
the deleted fiber has finite $g_Y$-length, whereas
\[
g_N=g_Y+|t|^{-4}|dt|^2,\qquad
L_{g_N}([\delta,\varepsilon])\ge
\int_\delta^\varepsilon\frac{dt}{t^2}
=\frac1\delta-\frac1\varepsilon.
\]
The added term makes the end complete and changes the lengths used to
normalize the curvature. Along this segment a $g_N$-unit vector tangent
to the transverse disk has $g_Y$-norm of order $|t|^2$. Thus the uniform
negative upper bound for $g_Y$ cannot be inferred for $g_N$ from the graph formula.

\begin{table}[htbp]
\caption{The two complete non-Stein surfaces}\label{tab:surfaces}
\centering
\small
\renewcommand{\arraystretch}{1.17}
\begin{tabular*}{\linewidth}{@{\extracolsep{\fill}}lll@{}}
\hline
 & \textbf{Universal cover $M$} & \textbf{Fiber complement $N$}\\
\hline
Ambient variety & $E\times\mathbb P^6$ & $\mathbb P^1\times\mathbb P^6$\\
Compact surface & $S$, $\pi_1(S)\simeq\Z^2$ & $Y$, $\pi_1(Y)=0$\\
Open surface & $S\times_E\C$ & $Y\setminus p^{-1}(\infty)$\\
Simple connectivity & Lefschetz and coverings & Hamm--L\^e theorem\\
Complete metric & $\pi^*g$ & $g_Y|_N+r^*g_0$\\
Bisectional curvature & $-b\le\operatorname{Bisec}\le-a<0$ & $\operatorname{Bisec}<0$, $\sup\operatorname{Bisec}=0$\\
Critical values & Infinitely many for $h$ & Finitely many for $r$\\
Regular fibers & Compact connected curves & Compact connected curves\\
Bounded holomorphic functions & Constants & Constants\\
\hline
\end{tabular*}
\end{table}

\section{Comparison with Wu's theorem}\label{sec:wu}

Wu's theorem \cite{Wu67K} states that a complete simply connected K\"ahler
manifold with nonpositive Riemannian sectional curvature $K\le 0$ is Stein. In particular, this holds when $K<0$.
Indeed, the squared distance from any fixed point is a smooth strictly
plurisubharmonic exhaustion \cite[Theorem~1(i)--(ii)]{GreeneWu71}.
This argument requires control of all real two-planes.

For real unit vectors $X,Y$, write $Q(X,Y)=R(X,Y,Y,X)$, with the sign
chosen so that $Q(X,Y)=K(X,Y)$ for an orthonormal pair. The K\"ahler
symmetries and the first Bianchi identity give
\[
R(X,JX,JY,Y)=Q(X,Y)+Q(X,JY).
\]
The left side is the holomorphic bisectional curvature of the complex
lines generated by $X$ and $Y$. Nonpositive sectional curvature makes
both terms nonpositive. Negativity of their sum alone does not control
the sign of either term. In fact, since neither $M$ nor $N$ is Stein,
Wu's theorem forces each of the two metrics to have a real two-plane
of positive sectional curvature. Thus even in complex dimension two,
\[
\operatorname{HBC}<0\quad\not\Longrightarrow\quad K\le 0.
\]

The same surface $M$ shows that none of the weaker conditions
$\operatorname{HBC}\le 0$, $\operatorname{HSC}<0$, or
$\operatorname{Ric}<0$ suffices for Steinness, even for complete
noncompact simply connected K\"ahler surfaces. Indeed, on $M$ we have
$\operatorname{HBC}\le -a<0$.
For a unit $(1,0)$-vector $U$ and a unitary frame
$e_1,e_2$, the diagonal and the trace of the bisectional curvature give
\[
\operatorname{HSC}(U)=\operatorname{Bisec}(U,U)\le -a,\qquad
\operatorname{Ric}(U,\bar U)=\sum_{j=1}^2\operatorname{Bisec}(U,e_j)\le -2a.
\]
Thus $M$ fails to be Stein even though its holomorphic sectional curvature
and its Ricci curvature both admit uniform negative upper bounds.

\smallskip
\noindent\textbf{Additional hypotheses.}
The commentary \cite[pp.~213--214]{Commentary26}
also considers Riemann domains over $\C^n$. Let $V$ be such a domain
with a complete K\"ahler metric of nonpositive holomorphic sectional
curvature. By the Griffiths--Shiffman theorem
\cite[Theorem~8.2]{Siu78Levi}, the identity of this Riemann domain extends
to a holomorphic map from its envelope of holomorphy back to $V$.
If $j:V\to\widehat V$ is the canonical map and $P:\widehat V\to V$
is the extension, then $P\circ j=\mathrm{id}_V$. The other composition
is the identity on the open set $j(V)$ and hence on $\widehat V$.
Thus $V$ is biholomorphic to its Stein envelope. Neither surface in this
paper can be a Riemann domain over $\C^2$. Indeed, both components of
any holomorphic map to $\C^2$ factor through the same projection
($h$ on $M$, $r$ on $N$), so its differential has rank at most one.

Lee \cite{Lee22Stein} assumes Steinness to obtain a complete negative
K\"ahler--Einstein metric under a uniform negative upper bound on
holomorphic sectional curvature. Bakkacha \cite[Theorem~3.6]{Bakkacha24}
studies global pinching from boundary pinching on bounded domains,
where the Riemann domain hypothesis is automatic.

For $u=h$ or $r$, the function $|u|^2$ is a plurisubharmonic exhaustion
with Levi form $i\partial u\wedge\overline{\partial u}$, which vanishes
on vectors tangent to the fibers. As explained in
Section~\ref{sec:criterion}, the compact curves in these fibers rule
out every strictly plurisubharmonic exhaustion.
The question in \cite[p.~215, item~3]{Commentary26} concerns complete
simply connected K\"ahler manifolds of dimension at least three with
$\operatorname{HBC}<0$ and no positive-dimensional compact analytic
subsets. Our examples have dimension two and contain compact curves, so they
leave this question unanswered.

\section{Bounded holomorphic functions and coordinates}\label{sec:bounded}

Let $H^\infty(V)$ denote the algebra of bounded holomorphic functions
on a complex manifold $V$. Our surfaces $M$ and $N$ have
$H^\infty(M)=H^\infty(N)=\C$, although both admit a proper holomorphic surjection
onto $\C$. The same Liouville property can occur on a Stein manifold.
We compare the roles of one-sided and two-sided bounds on the
sectional curvature of real two-planes.

\smallskip
\noindent\textbf{A one-sided curvature bound.}
For a complete simply connected K\"ahler manifold with $K\le-1$,
Yau \cite[Problem~38]{Yau82Problems} asks for a nonconstant bounded
holomorphic function and for a branched immersion onto a bounded domain.
In complex dimension one the manifold is biholomorphic to the disk
\cite[Theorem~38.1, p.~237]{Commentary26}. The review in \cite{Commentary26} predates the two preprints
discussed below.

For some sufficiently large finite complex dimension $m$, the preprint
\cite[Theorem~1.1]{OAI:One-sided-negative-sectional-curvature-and-the-holomorphic-Liouville-property-September-25-2026} reports a domain $T\subset\C^m$
diffeomorphic to $\mathbb R^{2m}$ with a complete K\"ahler metric satisfying
\[
K_T\le-1,\qquad \inf K_T=-\infty,\qquad H^\infty(T)=\C.
\]
Every bounded holomorphic map from $T$ to any $\C^k$ is therefore constant
in each component. In particular, $T$ admits neither a branched
immersion nor a biholomorphism onto a bounded domain.

\smallskip
\noindent\textbf{Two-sided pinching.}
The threefold in \cite[Theorem~1.1]{OAI:A-negatively-pinched-Kahler-threefold-without-bounded-holomorphic-coordinates-September-25-2026} has two independent
bounded coordinate functions. Yet every bounded holomorphic map to
$\C^3$ has a critical point. We recall the argument to emphasize the
difference between these assertions.

Put $B=\mathbb B^2$, $\psi(z)=-\log(1-|z|^2)$ and consider
\[
D_\phi=\{(z,w)\in B\times\C:e^{\phi(z)}|w|^2<1\},\qquad
\Phi_\lambda=\lambda\psi-\log(1-e^\phi|w|^2).
\]
Contracting $w$ linearly to zero retracts $D_\phi$ onto $B\times\{0\}$,
so $D_\phi$ is contractible. The projections $z_1,z_2$ are bounded.
Proposition~2.1 of \cite{OAI:A-negatively-pinched-Kahler-threefold-without-bounded-holomorphic-coordinates-September-25-2026} supplies a smooth strictly
plurisubharmonic weight $\phi$. At the origin in every centered ball
chart, the eigenvalues of its complex Hessian lie between two fixed
positive constants, and the first and mixed second derivatives of the
Hessian coefficients are uniformly bounded. By Proposition~2.2 of
the same preprint, for sufficiently large $\lambda$ the metric with
K\"ahler form $i\partial\bar\partial\Phi_\lambda$ is complete and satisfies
$-b^2\le K\le-a^2<0$ on all real two-planes. The key analytic property
of the same weight is that no $H\in\mathcal O(B)$ and $C_H\in\mathbb R$
satisfy
\begin{equation}\label{eq:minorant}
\operatorname{Re} H(z)\le C_H+4\log\frac{1}{1-|z|}+\phi(z)
\qquad(z\in B).
\end{equation}

To see how this property obstructs bounded coordinates, let $F:D_\phi\to\C^3$ be holomorphic with $|F_j|\le C$,
where $C>0$. On the zero section, the Cauchy estimates in the base
and in the fiber of radius $e^{-\phi(z)/2}$ give
\[
|\partial_{z_i}F_j(z,0)|\le\frac{C}{1-|z|},\qquad
|\partial_wF_j(z,0)|\le Ce^{\phi(z)/2}.
\]
Expanding $d(z)=\det F'(z,0)$ gives
$|d(z)|\le 6C^3e^{\phi(z)/2}(1-|z|)^{-2}$.
If $d$ never vanished, simple connectivity of $B$ would give a
holomorphic logarithm. Then $H=2\log d$ would satisfy
\eqref{eq:minorant} with $C_H=2\log(6C^3)$. Thus $F$ has a critical
point even on the zero section. This excludes a biholomorphism onto
a bounded domain. It does not rule out a map with branching.

\begin{table}[htbp]
\caption{Complete K\"ahler manifolds without a bounded domain realization}
\label{tab:bounded}
\centering
\small
\renewcommand{\arraystretch}{1.18}
\begin{tabular*}{\linewidth}{@{\extracolsep{\fill}}lllll@{}}
\hline
\textbf{Manifold} & $\dim_{\C}$ & \textbf{Curvature} & \textbf{Stein} & $H^\infty$\\
\hline
$M$ (Theorem~\ref{thm:main}) & $2$ & $-b\le\operatorname{HBC}\le-a<0$ & No & Constants only\\
$D_\phi$ \cite{OAI:A-negatively-pinched-Kahler-threefold-without-bounded-holomorphic-coordinates-September-25-2026} & $3$ & $-b^2\le K\le-a^2<0$ & Yes & Contains $z_1,z_2$\\
$T$ \cite{OAI:One-sided-negative-sectional-curvature-and-the-holomorphic-Liouville-property-September-25-2026} & $m$ & $K\le-1$, $\inf K=-\infty$ & Yes & Constants only\\
\hline
\end{tabular*}
\end{table}

By Wu's theorem both domains in Table~\ref{tab:bounded} are Stein.
Neither example settles whether two-sided negative pinching of $K$
forces $H^\infty(V)\ne\C$ under completeness and simple connectivity.
The Lean formalization described in \cite{PinchedLean26} concerns the
threefold $D_\phi$. The one-sided example $T$ is a separate construction.

\smallskip
\noindent\textbf{The surface case.}
Does every complete simply connected K\"ahler surface with
$-b^2\le K\le-a^2<0$ admit a biholomorphism onto a bounded domain
in $\C^2$? Our surfaces fail the sectional curvature hypothesis by
Section~\ref{sec:wu}. The threefold argument suggests a specific
difficulty with reducing the dimension.

Replace $B$ by the unit disk $\Delta$ in the definition of $D_\phi$.
For a holomorphic map $F$ from this Hartogs surface to $\C^2$ with
$|F_j|\le C$, the same estimates give
\[
|\det F'(z,0)|\le \frac{2C^2 e^{\phi(z)/2}}{1-|z|}.
\]
Thus it would suffice to obtain the same metric conclusion on this
Hartogs surface and to exclude, for every $H\in\mathcal O(\Delta)$
and every constant $C_H$, the bound
\[
\operatorname{Re}H(z)\le C_H+2\log\frac{1}{1-|z|}+\phi(z)
\qquad(z\in\Delta).
\]
The method of \cite[\S\,1.2]{OAI:A-negatively-pinched-Kahler-threefold-without-bounded-holomorphic-coordinates-September-25-2026} tests the corresponding
inequality on spheres using probability measures representing evaluation
at the origin. On a circle $|z|=r$, any such measure must be normalized
arclength. Indeed, testing on $z^k$ for $k\ge1$ and taking conjugates
annihilates every nonconstant Fourier mode. For subharmonic $\phi$, the
resulting mean of $\phi$ is at least $\phi(0)$. Hence the mean of the
right-hand side tends to $+\infty$ as $r\to1$, whereas the threefold
argument requires averages tending to $-\infty$. This rules out that
particular test on circles and leaves the surface question undecided.

\bibliographystyle{alpha}
\bibliography{reference}
\end{document}